\documentclass[12pt]{amsart}

\usepackage{amsmath, amscd, amssymb, amsthm, verbatim}

\usepackage[margin=1in]{geometry}
\usepackage{amsmath,amssymb,amsthm,mathtools}
\usepackage{enumitem}
\usepackage{hyperref}
\usepackage{microtype}
\usepackage[T1]{fontenc}
\usepackage{lmodern}

\hypersetup{colorlinks=true,linkcolor=blue,citecolor=blue,urlcolor=blue}

\numberwithin{equation}{section}
\newtheorem{theorem}{Theorem}[section]
\newtheorem{lemma}{Lemma}[section]
\newtheorem{remark}{Remark}[section]

\newcommand{\Ric}{\operatorname{Ric}}
\newcommand{\Hess}{\operatorname{Hess}}
\newcommand{\diam}{\operatorname{diam}}
\newcommand{\Per}{\operatorname{Per}}
\newcommand{\divg}{\operatorname{div}}
\newcommand{\rank}{\operatorname{rank}}
\newcommand{\tr}{\operatorname{tr}}
\newcommand{\dmu}{\,d\mu}

\newcommand{\dA}{\,dA}

\begin{document}

\title[First Betti Number Under Bakry--\'{E}mery Ricci Curvature Bound]{An Estimate For The First Betti Number Under Lower Bakry--\'{E}mery Ricci Curvature Bound}

\author{Hongxin Guo \and Bohua Xiao}

\address{Department of mathematics, Wenzhou University, Wenzhou, Zhejiang 325035, China.}
\email{guo@wzu.edu.cn}
\address{Department of mathematics, Wenzhou University, Wenzhou, Zhejiang 325035, China.}
\email{15687230847@163.com}

\begin{abstract}
We establish a weighted Sobolev inequality on compact smooth metric measure spaces under a lower bound on the 
Bakry–\'{E}mery Ricci tensor, with an explicit constant depending on the dimension, curvature bound, and diameter. 
As a consequence, we prove an upper bound for the first Betti number of the manifold using the 
weighted Bochner formula, Kato’s inequality, and an iterative Moser argument. 
The estimate is fully quantitative and depends only on the geometric data of the space.

\end{abstract}

\maketitle
\section{Introduction}

Let $(M^n,g,e^{-f}dv_g)$ be a complete smooth metric measure space, where $(M^n,g)$ is an $n$-dimensional complete Riemannian manifold, $dv_g$ denotes the volume element of $g$, and $f$ is a smooth function on $M$ called the potential function. The weighted volume element is
denoted by $d\mu := e^{-f}dv_g.$ The $m$-Bakry--\'{E}mery Ricci curvature (\cite{BakryEmery1985}, \cite{Lott2003}) associated to $(M^n,g,e^{-f}dv_g)$ is defined for $m>n$ by
\[
\Ric_f^{m,n} := \Ric + \Hess f - \frac{1}{m-n}df \otimes df ,
\]
where $\Ric$ is the Ricci curvature of $(M^n,g)$ and $\Hess$ is the Hessian with respect to the metric $g$. The $m$-Bakry--\'{E}mery Ricci curvature is a natural generalization of Ricci curvature on Riemannian manifolds. In the limiting case $m=\infty$, we set
\[
\Ric_f = \Ric_f^{\infty,n} = \Ric + \Hess f,
\]
which is called the Bakry--\'{E}mery Ricci curvature. Manifolds satisfying $\Ric_f=cg$ for a constant $c$ are called gradient Ricci solitons, which play a crucial role in the singularity analysis of the Ricci flow. With respect to the weighted volume element the natural self-adjoint Laplacian operator is the $f$-Laplacian
\[
\Delta_{f}u = \Delta u - \langle \nabla f,\nabla u\rangle .
\]

where
\[
  \Delta u=\operatorname{div}(\nabla u)=\tr \Hess u.
\]

A central theme in Riemannian geometry is understanding how curvature conditions govern the topology of a manifold. In his classical work, Gromov \cite{Gromov1981} demonstrated that the Betti numbers of closed manifolds admit upper bounds in terms of dimension, a lower sectional curvature bound, and diameter, using geometric and topological arguments based on covering techniques. In the noncompact setting, there exist complete manifolds with positive Ricci curvature, quadratically asymptotically nonnegative sectional curvature, and infinite higher-degree Betti numbers \cite{JiangYang}. These noncompact examples concern higher-degree Betti numbers and show that positive Ricci curvature alone does not control all Betti numbers in the noncompact setting.

Gallot \cite{Gallot1983} developed an analytic approach relying on Sobolev inequalities, Bochner-type formulas, and iteration arguments. The present paper adopts this analytic perspective in the setting of smooth metric measure spaces. In this context, the Bakry--\'{E}mery Ricci tensor serves as the natural analogue of the Ricci curvature adapted to the weighted measure. A number of comparison and topological results under Bakry--\'{E}mery curvature assumptions have been established, most notably by Wei and Wylie \cite{WeiWylie2009}. Furthermore, the analytic structure of smooth metric measure spaces has received considerable attention, including heat kernel estimates  \cite{wu} and gradient estimates for nonlinear equations \cite{WangYangChen, zhao}.

In this paper, we first give a detailed proof of the Sobolev inequality under a lower bound on the $m$-Bakry--\'{E}mery Ricci tensor following the ideas of Munteanu-Wang \cite{MW2011} and Wang-Wei \cite{WangWei}. We then use the Bochner technique to prove that, under the same curvature condition, an upper bound for the first Betti number can be obtained. Our main theorem is
\begin{theorem}[First Betti number estimate]\label{thm:betti}
Let $(M^n,g,e^{-f}dv_g)$ be a compact connected smooth metric measure space without boundary.
Assume $m>n\ge2$ and
\[
  \Ric_f^{m,n}\ge -(m-1)K g
\]
for some $K\ge0$.  Let $D=\diam(M)$.  Then there exists a constant
$C=C(n,m,\sqrt{K}D)$ such that
\[
  b_1(M)\le C(n,m,\sqrt{K}D).
\]
More explicitly, if $A$ is the Sobolev constant from Lemma~\ref{lem:sobolev},
\[
  \sigma=\frac{2m-1}{2m-2},\qquad \lambda=(m-1)K,
\]
and
\[
  C_*=
  \prod_{j=0}^{\infty}
  \left[
    A\left(1+D^2\lambda\frac{\sigma^{2j}}{2\sigma^j-1}\right)
  \right]^{\frac{1}{2\sigma^j}},
\]
then
\[
  b_1(M)\le nC_*^2.
\]
\end{theorem}
\begin{remark}
Galloway--Khuri--Woolgar \cite[Theorem~7.7]{GKW} obtain a first Betti number bound for non-gradient generalized Bakry--\'{E}mery tensors, with an additional uniform bound on the vector field (or on the potential in the gradient case). Their result follows from volume comparison. In their notation the dimension parameter is $m-n$ rather than our $m$.
Let $\kappa=-(m-1)K$. The curvature assumption
$\Ric_f^{m,n}\ge\kappa g$ means that $(M,d_g,e^{-f}dv_g)$ satisfies the $\mathrm{CD}(\kappa,m)$ condition. Since its Cheeger energy is quadratic, it also satisfies the corresponding $\mathrm{RCD}^*(\kappa,m)$ condition. Mondello--Mondino--Perales \cite[Theorem~1.1]{MMP} establish an upper bound for the revised first Betti number of compact $\mathrm{RCD}^*(\kappa,N)$ spaces, depending only on $N$ and $\kappa D^2$, for any finite real $N\ge1$. In the smooth setting, their revised first Betti number agrees with the ordinary first Betti number, so their theorem already gives a bound under our assumptions, including non-integer $m$.
Moreover, if $q=m-n$ is an integer with $q\ge2$, Lott's warped-product construction \cite[Theorem~3 and Eq.~(2.1)]{Lott2003} equips $M\times S^q$ with
\[
 g_\varepsilon=g+\varepsilon^2e^{-2f/q}g_{S^q}.
\]
For sufficiently small $\varepsilon>0$, its Ricci curvature is bounded below by $-(m-1)K g_\varepsilon$, its diameter is at most $D+O(\varepsilon)$, and its first Betti number is $b_1(M)$. Thus Gallot's estimate \cite{Gallot1983} already yields a bound in this case.

The contribution of the present work is a direct weighted-analytic proof on smooth metric measure spaces, using the weighted Bochner formula, Kato's inequality, a weighted Sobolev inequality and Moser iteration.
In particular, we obtain $b_1(M)\leq nC_*^2$, with an explicit infinite-product representation of $C_*$ in terms of the Sobolev constant $A$ and controlled dependence on the geometric parameters. Moreover, Lemma~\ref{lem:sobolev} gives a self-contained weighted $(2,2\sigma)$-Sobolev inequality on compact manifolds with $\Ric_f^{m,n}\ge -(m-1)K$, which may be useful beyond the Betti number application.
\end{remark}
\subsection*{Acknowledgments}
This work was supported by the National Natural Science Foundation of China (grant no.
11971355) and the Natural Science Foundation of Zhejiang Province (grant no. LY22A010007).
We thank the anonymous referee for a careful reading and a detailed, constructive report that led to significant improvements in the clarity and exposition of this paper.

\section{Preliminaries}
In this section we introduce notation and collect the results used below. Throughout the compact arguments, $M$ is connected and has no boundary. For $1\le p<\infty$, we use the normalized weighted norms
\[
 \|u\|_{p,f}=\left(\frac1{\mu(M)}\int_M|u|^p\dmu\right)^{1/p},
 \qquad \|u\|_\infty=\sup_M|u|,
\]
for functions and sections of metric vector bundles. We write $dA_f=e^{-f}dA$ for weighted hypersurface area. All balls are open geodesic balls. For every $x\in M$, the sphere $\{d(x,\cdot)=D\}$ is contained in the cut locus of $x$, hence has zero weighted volume; consequently $\mu(B_x(D))=\mu(M)$.
For differential forms, let $\delta$ be the ordinary codifferential.  The weighted
codifferential is the formal adjoint of $d$ with respect to the weighted inner product
\[
  (\alpha,\beta)_f=\int_M\langle \alpha,\beta\rangle\dmu.
\]
It is given by
\[
  \delta_f=e^f\delta e^{-f}=\delta+\iota_{\nabla f}.
\]
The $f$-weighted Hodge Laplacian is
\[
  \Delta_{f,H}=d\delta_f+\delta_f d.
\]

\begin{lemma}\label{lem:green}
Let $(M,g,d\mu)$ be compact without boundary.  Then, for all smooth functions $u,v$,
\[
  \int_M v\Delta_f u\dmu
  =-
  \int_M\langle \nabla v,\nabla u\rangle\dmu.
\]
\end{lemma}

\begin{proof}
Since $d\mu=e^{-f}dv_g$,
\[
 \divg(e^{-f}v\nabla u)=
 e^{-f}v\Delta u+e^{-f}\langle\nabla v,\nabla u\rangle
 -e^{-f}v\langle\nabla f,\nabla u\rangle.
\]
Integrating over $M$ and using the divergence theorem gives the result.
\end{proof}

\begin{lemma}[Weighted Bochner formula for closed one-forms]\label{lem:bochner}
Let $\omega$ be a closed one-form on $M$. Then
\[
  \frac12\Delta_f |\omega|^2
  =|\nabla \omega|^2+\Ric_f(\omega^\sharp,\omega^\sharp)-
  \langle \Delta_{f,H}\omega,\omega\rangle.
\]
In particular, if $\Delta_{f,H}\omega=0$, then
\[
  \frac12\Delta_f |\omega|^2
  =|
\nabla \omega|^2+\Ric_f(\omega^\sharp,\omega^\sharp).
\]
\end{lemma}

\begin{proof}
First, by the Bochner formula for $1$-forms, we have
\[
\frac12 \Delta |\omega|^2
=
|\nabla \omega^\sharp|^2
+
D_{\omega^\sharp}\operatorname{div}(\omega^\sharp)
+
\operatorname{Ric}(\omega^\sharp,\omega^\sharp).
\]
Since $|\nabla \omega^\sharp|=|\nabla \omega|$, and since
\[
\delta \omega = -\operatorname{div}(\omega^\sharp),
\]
we get
\[
D_{\omega^\sharp}\operatorname{div}(\omega^\sharp)
=
\left\langle \nabla (\operatorname{div}\omega^\sharp),\omega^\sharp \right\rangle
=
-\langle d\delta\omega,\omega\rangle .
\]
Because $\omega$ is closed, namely $d\omega=0$, we have
\[
\Delta_H\omega
=
(d\delta+\delta d)\omega
=
d\delta\omega .
\]
Therefore
\begin{equation}\label{Laplace}
\frac12 \Delta |\omega|^2
=
|\nabla \omega|^2
+
\operatorname{Ric}(\omega^\sharp,\omega^\sharp)
-
\langle \Delta_H\omega,\omega\rangle .
\end{equation}

Now we pass from the ordinary Laplacian to the weighted Laplacian.
By definition,
\[
\Delta_f |\omega|^2
=
\Delta |\omega|^2
-
\langle \nabla f,\nabla |\omega|^2\rangle .
\]
Hence
\begin{equation}\label{f laplace}
\frac12 \Delta_f |\omega|^2
=
\frac12 \Delta |\omega|^2
-
\frac12 \langle \nabla f,\nabla|\omega|^2 \rangle .
\end{equation}

Next we compute the weighted Hodge Laplacian. Since
\[
\delta_f=\delta+i_{\nabla f},
\]
we have
\begin{equation}\label{homotopy}
\begin{aligned}
\Delta_{f,H}\omega
&=
(d\delta_f+\delta_f d)\omega  \\
&=
\bigl(d(\delta+i_{\nabla f})+(\delta+i_{\nabla f})d\bigr)\omega  \\
&=
(d\delta+\delta d)\omega
+
(di_{\nabla f}+i_{\nabla f}d)\omega  \\
&=
\Delta_H\omega+\mathcal L_{\nabla f}\omega ,
\end{aligned}
\end{equation}
where in the last equality we used Cartan's homotopy formula
\[
\mathcal L_{\nabla f}=di_{\nabla f}+i_{\nabla f}d .
\]
Then, combining \eqref{Laplace}, \eqref{f laplace}, and \eqref{homotopy}, we get
\begin{equation}\label{2.5}
\begin{aligned}
\frac12 \Delta_f |\omega|^2
&=|\nabla \omega|^2+\Ric(\omega^\sharp,\omega^\sharp)
  -\langle \Delta_{f,H}\omega,\omega\rangle\\
&\quad-\frac12\langle\nabla f,\nabla|\omega|^2\rangle
  +\langle\mathcal L_{\nabla f}\omega,\omega\rangle.
\end{aligned}
\end{equation}
So it remains to show that
\[
\frac12 \langle \nabla f,\nabla |\omega|^2\rangle
=\langle \mathcal L_{\nabla f}\omega ,\omega \rangle-\operatorname{Hess}f(\omega^{\sharp} ,\omega^{\sharp})
\]

Firstly,
\[
\begin{aligned}
\frac{1}{2}\langle \nabla f,\nabla |\omega|^2\rangle
&=
\frac{1}{2}\nabla f\, \langle \omega^\sharp,\omega^\sharp\rangle\\
&=
\langle\nabla_{\nabla f}\omega^\sharp,\omega^\sharp\rangle\\
&=
\langle\nabla_{\omega^\sharp}\nabla f+\mathcal L_{\nabla f}\omega^\sharp,\omega^\sharp\rangle\\
&=
\operatorname{Hess}f(\omega^\sharp,\omega^\sharp)
+
\langle \mathcal L_{\nabla f}\omega^\sharp,\omega^\sharp\rangle.
\end{aligned}
\]

On the other hand we have
\[
\begin{aligned}
\langle \mathcal L_{\nabla f}\omega^\sharp,\omega^\sharp \rangle
&=
\omega(\mathcal L_{\nabla f}\omega^\sharp)\\
&=
\nabla f \langle\omega^\sharp,\omega^\sharp\rangle
-
\langle\omega,\mathcal L_{\nabla f}\omega\rangle\\
&=
2\langle \nabla_{\nabla f}\omega^\sharp,\omega^\sharp  \rangle
-
\langle\omega,\mathcal L_{\nabla f}\omega\rangle\\
&=
2\langle\nabla_{\omega^\sharp}\nabla f,\omega^\sharp\rangle
+
2\langle\mathcal L_{\nabla f}\omega^\sharp,\omega^\sharp\rangle
-
\langle\omega,\mathcal L_{\nabla f}\omega\rangle.
\end{aligned}
\]

Thus
\[
\frac12 \langle \nabla f,\nabla |\omega|^2\rangle
=
-\operatorname{Hess}f(\omega^\sharp,\omega^\sharp)
+
\langle \mathcal L_{\nabla f}\omega,\omega\rangle .
\]

This proves the lemma.

\end{proof}

The following result is due to P. Li \cite{Li1980}.
\begin{lemma}[P. Li]\label{lem:li}
Let $(M^n,g,d\mu=e^{-f}dv_g)$ be a compact Riemannian manifold.  Let
$E\to M$ be a real vector bundle of rank $r$ with a smoothly varying inner product.
Let
\[
  V\subset \Gamma(E)
\]
be a finite-dimensional subspace.  For $s\in \Gamma(E)$, define
\[
  \|s\|_\infty=\max_{x\in M}|s(x)|,
  \qquad
  \|s\|_{2,f}=\left(\frac1{\mu(M)}\int_M |s|^2\dmu\right)^{1/2}.
\]
Set
\[
  C_f(V)=\sup_{s\in V,\,s\ne0}\frac{\|s\|_\infty}{\|s\|_{2,f}}.
\]
Then
\[
  \dim V\le rC_f(V)^2.
\]
\end{lemma}

\section{The key lemma}
In this section we assume the hypotheses of Theorem~\ref{thm:betti}, with $D=\diam(M)$. We first prove three technical lemmas and then the Sobolev inequality.

\begin{lemma}\label{lem:jacobian}
Let $p\in M$ and let $r=d(p,\cdot)$.  Outside the cut locus of $p$,
\[
  \Delta_f r\le (m-1)\sqrt K\coth(\sqrt K r),
\]
with the usual interpretation $(m-1)/r$ if $K=0$.  Consequently, if
\[
  J_f(p,t,\xi)=e^{-f(\exp_p(t\xi))}J(p,t,\xi)
\]
is the weighted polar Jacobian, then for $0<s<t\le D$ before the cut time in direction $\xi$,
\begin{equation}\label{eq:jcomp}
  \frac{J_f(p,t,\xi)}{J_f(p,s,\xi)}
  \le
  C_J\left(\frac ts\right)^{m-1},
  \qquad
  C_J=e^{(m-1)\sqrt K D}.
\end{equation}
Moreover, for $0<r_1<r_2\le D$,
\begin{equation}\label{eq:vcomp}
  \frac{\mu(B_x(r_2))}{\mu(B_x(r_1))}
  \le
  C_J\left(\frac{r_2}{r_1}\right)^m.
\end{equation}
In particular,
\begin{equation}\label{eq:lowerball}
  \mu(B_x(r))\ge C_J^{-1}\left(\frac rD\right)^m\mu(M),
  \qquad 0<r\le D.
\end{equation}
\end{lemma}

\begin{proof}
Let $h=\Delta_f r$ along a minimizing geodesic.  The usual Riccati inequality,
combined with
\[
  \Ric_f^{m,n}(\partial_r,\partial_r)
  =\Ric(\partial_r,\partial_r)+f''-\frac{(f')^2}{m-n}
  \ge -(m-1)K,
\]
and the algebraic inequality
\[
  \frac{X^2}{n-1}+\frac{Y^2}{m-n}\ge \frac{(X-Y)^2}{m-1},
\]
gives
\[
  h'+\frac{h^2}{m-1}\le (m-1)K.
\]
Comparison with the model solution yields the stated Laplacian comparison.  Since
\[
  \frac d{dt}\log J_f(p,t,\xi)=\Delta_f r(\exp_p(t\xi)),
\]
integration and $\sqrt K\coth(\sqrt K t)\le t^{-1}+\sqrt K$ give \eqref{eq:jcomp} with $C_J=e^{(m-1)\sqrt K D}$, also when $K=0$.  The volume comparison follows by integrating in polar coordinates, and \eqref{eq:lowerball} follows from $\mu(B_x(D))=\mu(M)$.
\end{proof}

For the remainder of the proof, $C_D$ denotes a positive constant which may change from
line to line and satisfies
\begin{equation}\label{eq:CD}
  C_D\le C(m)e^{C(m)(1+\sqrt KD)}.
\end{equation}

\begin{lemma}\label{lem:separation}
Let $B=B_x(r)$ with $0<r\le D$.  Suppose that a smooth hypersurface $\Gamma$ separates
$B$ into disjoint open sets $D_1,D_2$:
\[
  B\setminus \Gamma=D_1\cup D_2.
\]
Then
\begin{equation}\label{eq:separation}
  \min\{\mu(D_1),\mu(D_2)\}
  \le
  C_D r\int_{\Gamma\cap B}e^{-f}\dA.
\end{equation}
\end{lemma}

\begin{proof}
  Relabeling $D_1,D_2$ if necessary,
we may assume
\begin{equation}\label{eq:D1choice}
  \mu(D_1\cap B_x(r/2))\le \frac12\mu(B_x(r/2)).
\end{equation}
It is enough to prove
\begin{equation}\label{eq:D1goal}
  \mu(D_1)\le C_D r\int_{\Gamma\cap B}e^{-f}\dA.
\end{equation}
Let $C(x)$ be the cut locus of $x$.  For $y\in D_1\setminus C(x)$, let $y^*$ be the first intersection point of the minimizing geodesic from $y$ to $x$ with $\Gamma$;
if this geodesic does not meet $\Gamma$, put $y^*=x$.

Fix $\alpha\in(0,1)$, to be chosen below.  First assume
\begin{equation}\label{eq:case1}
  \mu(D_1\cap B_x(r/2))\le \alpha\mu(D_1).
\end{equation}
Define
\[
  A_1=\{y\in D_1\setminus(C(x)\cup B_x(r/2)):y^*\notin B_x(r/4)\},
\]
\[
  A_2=\{y\in D_1\setminus(C(x)\cup B_x(r/2)):y^*\in B_x(r/4)\},
\]
and
\[
  A_3=
  \bigl(B_x(r/2)\setminus B_x(r/4)\bigr)
  \cap
  \bigcup_{y\in A_2}\operatorname{rod}(y),
\]
where, if $y=\exp_x(s\xi)$, then
\[
  \operatorname{rod}(y)=\{\exp_x(t\xi):r/4<t<s\}.
\]
Since the cut locus has measure zero,
\begin{equation}\label{eq:A1A2}
  \mu(A_1)+\mu(A_2)
  =\mu(D_1\setminus B_x(r/2))
  \ge (1-\alpha)\mu(D_1).
\end{equation}
Let $\Xi$ consist of the directions from $x$ meeting $A_2$ before the cut time.
For each $\xi\in\Xi$ the whole interval $r/4<u<r/2$ lies in the radial slice of $A_3$ and in $D_1$: moving inward from the defining point of $A_2$, the first crossing occurs inside $B_x(r/4)$, if it occurs at all. The radial slice $I_\xi$ of $A_2$ lies in $[r/2,r]$. For $t\in I_\xi$ and $r/4<u<r/2$, \eqref{eq:jcomp} gives
$J_f(x,t,\xi)\le 4^{m-1}C_J J_f(x,u,\xi)$.
Integrating over $I_\xi$ (length at most $r/2$) and averaging in $u$ over an interval of length $r/4$ gives
\[
 \int_{I_\xi}J_f(x,t,\xi)\,dt
 \le 2\cdot4^{m-1}C_J\int_{r/4}^{r/2}J_f(x,u,\xi)\,du.
\]
Integration over $\Xi$, with $C_0=2\cdot4^{m-1}C_J$, yields
\begin{equation}\label{eq:A2A3}
  \mu(A_2)\le C_0\mu(A_3),
\end{equation}
where $C_0\le C(m)e^{C(m)(1+\sqrt KD)}$ is fixed.  Since
$A_3\subset D_1\cap B_x(r/2)$, \eqref{eq:case1} gives
\begin{equation}\label{eq:A3small}
  \mu(A_3)\le \alpha\mu(D_1).
\end{equation}
Combining \eqref{eq:A1A2}--\eqref{eq:A3small}, we get
\[
  (1-\alpha)\mu(D_1)
  \le
  \mu(A_1)+C_0\alpha\mu(D_1).
\]
Choose
\[
  \alpha=\frac{1}{2(1+C_0)}.
\]
Then
\begin{equation}\label{eq:A1large}
  \mu(A_1)\ge \frac12\mu(D_1).
\end{equation}
On the other hand, for each $y\in A_1$, the corresponding first crossing point $y^*$
satisfies
\[
  d(x,y^*)\ge \frac r4,
  \qquad
  d(x,y)\le r.
\]
We record the change of variables that converts the estimates along rays into a hypersurface integral.
For a pole $p$, write $\gamma_\xi(t)=\exp_p(t\xi)$, let $c_p(\xi)$ be its cut time, and put
\[
 \Gamma_p=(\Gamma\cap B)\setminus(\{p\}\cup\operatorname{Cut}(p)),\qquad
 S_p(\xi)=\{s\in(0,c_p(\xi)):\gamma_\xi(s)\in\Gamma_p\}.
\]
Here $d\xi$ denotes the ordinary spherical measure on the unit tangent sphere $S_pM$.
The radial projection $\pi_p(\gamma_\xi(s))=\xi$ is smooth on the polar coordinate domain. Its tangential Jacobian on $\Gamma_p$ is
$|\langle\partial_t,\nu_\Gamma\rangle|/J(p,s,\xi)$, with $J$ the unweighted polar volume density. Indeed, contracting $J\,dt\wedge d\xi$ with the radial unit vector and restricting to $\Gamma_p$ gives the normal component of that vector times hypersurface area, in absolute value. The area formula for $\pi_p|_{\Gamma_p}$ thus gives
\begin{equation}\label{eq:angular}
 \int_{S_pM}\sum_{s\in S_p(\xi)}J_f(p,s,\xi)\,d\xi
 =\int_{\Gamma_p}|\langle\partial_t,\nu_\Gamma\rangle|\,dA_f
 \le\int_{\Gamma\cap B}dA_f.
\end{equation}
The sum counts all inverse images for almost every direction. Sard's theorem discards critical values of the projection. Cut-locus endpoints have zero volume, and every crossing strictly between the pole and a minimizing endpoint before its cut time belongs to the polar coordinate domain.

Apply this identity with $p=x$. If $t$ is the radius of an endpoint in $A_1$, its inward first crossing has radius $s\in S_x(\xi)$ with $r/4\le s\le t\le r$. Thus $t/s\le4$, and \eqref{eq:jcomp} gives
\[
 \int_{\{t:\gamma_\xi(t)\in A_1,\ t<c_x(\xi)\}}J_f(x,t,\xi)\,dt
 \le 4^{m-1} C_J r\!\sum_{s\in S_x(\xi)} J_f(x,s,\xi).
\]
Indeed the radii assigned to any one crossing have length at most $r$. Integrating over directions and applying \eqref{eq:angular} yields
\begin{equation}\label{eq:A1gamma}
  \mu(A_1)
  \le
  C_D r\int_{\Gamma\cap B}e^{-f}\dA.
\end{equation}
Together with \eqref{eq:A1large}, this proves \eqref{eq:D1goal} in the first case.
It remains to consider the case
\begin{equation}\label{eq:case2}
  \mu(D_1\cap B_x(r/2))>\alpha\mu(D_1).
\end{equation}
By \eqref{eq:D1choice},
\begin{equation}\label{eq:D2large}
  \mu(D_2\cap B_x(r/2))
  \ge
  \mu(D_1\cap B_x(r/2))
  >
  \alpha\mu(D_1).
\end{equation}
Take $W_0=D_1\cap B_x(r/2)$ and $W_1=D_2\cap B_x(r/2)$. We use the elementary selection argument behind Gromov's observation; compare \cite[Lemma~3.3]{WangWei}. Any minimizing segment between these two half-ball sets lies in $B$: its length is less than $r$, and every point on it is within $r/2$ of one endpoint. It therefore meets $\Gamma$.
For almost every pair $(z_0,z_1)\in W_0\times W_1$, the minimizing segment is unique. At least one orientation has its first crossing, as seen from the endpoint, in the half of the segment farther from the pole. Indeed, if the first crossing from $z_1$ is closer to $z_0$ than to $z_1$, every crossing is in that half, and the opposite orientation has the required property. The two favorable sets of pairs thus cover $W_0\times W_1$ up to a set of product measure zero. One has at least half the product measure. Fubini's theorem, with respect to $d\mu(z_0)d\mu(z_1)$, yields, after interchanging $W_0,W_1$ if needed, a point $w_0\in W_0$ such that
\begin{equation}\label{eq:W1prime}
  \mu(W_1')\ge \frac12\mu(W_1).
\end{equation}
Here $W_1'$ consists of the points $y\in W_1\setminus C(w_0)$ for which the first intersection $y^*$ with $\Gamma$ along the minimizing segment from $y$ to $w_0$ satisfies
\begin{equation}\label{eq:distancecondition}
  d(y,y^*)\le d(y^*,w_0).
\end{equation}
By \eqref{eq:case2}--\eqref{eq:W1prime},
\begin{equation}\label{eq:W1large}
  \mu(W_1')\ge \frac\alpha2\mu(D_1).
\end{equation}
Each minimizing segment joining these two half-ball points lies in $B$, since each point of the segment is within $r/2$ of an endpoint.
Use $p=w_0$ as pole, and write $J_\xi(t)=J_f(w_0,t,\xi)$ and $c(\xi)=c_{w_0}(\xi)$. Polar integration gives
\[
 T_\xi=\{t\in(0,c(\xi)):\gamma_\xi(t)\in W_1'\},\qquad
 \mu(W_1')=\int_{S_{w_0}M}\int_{T_\xi}J_\xi(t)\,dt\,d\xi .
\]
For almost every $\xi$ and each $s\in S_{w_0}(\xi)$, let $T_{\xi,s}$ consist of the radii in $T_\xi$ whose first crossing on the way back to $w_0$ occurs at $\gamma_\xi(s)$. These sets partition $T_\xi$. By \eqref{eq:distancecondition}, $t-s\le s$, and the segment length is less than $r$. Hence $T_{\xi,s}\subset[s,\min(2s,r,c(\xi))]$. By \eqref{eq:jcomp},
\[
 \int_{T_{\xi,s}}J_\xi(t)\,dt
 \le 2^{m-1}C_J J_\xi(s)|T_{\xi,s}|\le 2^{m-1}C_J r J_\xi(s),
\]
where $|T_{\xi,s}|$ is its one-dimensional Lebesgue measure. Summing at fixed $\xi$, integrating over directions, and applying \eqref{eq:angular} with $p=w_0$ gives
\begin{equation}\label{eq:W1gamma}
\begin{aligned}
 \mu(W_1')&=\int_{S_{w_0}M}\sum_{s\in S_{w_0}(\xi)}\int_{T_{\xi,s}}J_\xi(t)\,dt\,d\xi\\
 &\le 2^{m-1}C_J r\int_{S_{w_0}M}\sum_{s\in S_{w_0}(\xi)}J_\xi(s)\,d\xi\\
 &=2^{m-1}C_J r\int_{\Gamma_{w_0}}|\langle\partial_t,\nu_\Gamma\rangle|\,dA_f
 \le 2^{m-1}C_J r\int_{\Gamma\cap B}dA_f .
\end{aligned}
\end{equation}
Combining \eqref{eq:W1large} and \eqref{eq:W1gamma} gives \eqref{eq:D1goal}. Thus
\eqref{eq:D1goal} holds in both cases.  Since $D_1$ was chosen to satisfy
\eqref{eq:D1choice}, the desired estimate follows.
\end{proof}

\begin{lemma}[Weighted Neumann--Poincar\'{e} inequality]\label{lem:poincare}
For every geodesic ball $B=B_x(r)$, $0<r\le D$, and every $\psi\in C^\infty(B)$ with $\psi,|\nabla\psi|\in L^2(B,d\mu)$,
\begin{equation}\label{eq:poincare}
  \int_B |\psi-\psi_B|^2\dmu
  \le
  C_D r^2\int_B|\nabla\psi|^2\dmu,
  \qquad
  \psi_B=\frac1{\mu(B)}\int_B\psi\dmu.
\end{equation}
\end{lemma}

\begin{proof}
Let $C_S$ be the constant in Lemma~\ref{lem:separation} and set $h=(C_Sr)^{-1}$. That lemma gives
\[
 h\min\{\mu(E),\mu(B\setminus E)\}
 \le \Per_\mu(E;B),\qquad
 \Per_\mu(E;B)=\int_{\partial E\cap B}dA_f,
\]
for smooth relative subdomains $E$ of $B$. We give the coarea proof of the Neumann--Cheeger estimate \cite{Cheeger1970}, which requires no smoothness or convexity of $\partial B$.
Choose a weighted median $a$ of $\psi$, so that
$\mu(\{\psi>a\}),\mu(\{\psi<a\})\le\mu(B)/2$, and put
$u_+=(\psi-a)_+$ and $u_-=(a-\psi)_+$. For $u=u_+$ or $u_-$, almost every positive superlevel set has smooth relative boundary and volume at most $\mu(B)/2$. The layer-cake and weighted coarea formulas give
\[
\begin{aligned}
 h\int_Bu^2\dmu
 &\le\int_0^\infty\Per_\mu(\{u^2>t\};B)\,dt
   =\int_B|\nabla(u^2)|\dmu\\
 &\le2\left(\int_Bu^2\dmu\right)^{1/2}
        \left(\int_B|\nabla u|^2\dmu\right)^{1/2}.
\end{aligned}
\]
These formulas may first be applied to truncations and then passed to the limit. Consequently,
\[
 \int_Bu^2\dmu\le4h^{-2}\int_B|\nabla u|^2\dmu.
\]
Adding the inequalities for $u_+$ and $u_-$ and using the minimizing property of the weighted mean yields
\[
 \int_B|\psi-\psi_B|^2\dmu
 \le\int_B|\psi-a|^2\dmu
 \le4C_S^2r^2\int_B|\nabla\psi|^2\dmu.
\]
Since $4C_S^2$ still satisfies \eqref{eq:CD}, this proves \eqref{eq:poincare}.
\end{proof}
Now we are ready to prove our key lemma.
\begin{lemma}[Sobolev inequality]\label{lem:sobolev}
Let $(M^n,g,e^{-f}dv_g)$ be compact and connected without boundary. Assume $m>n\ge2$ and
\[
  \Ric_f^{m,n}\ge -(m-1)K g,
  \qquad K\ge0.
\]
Then there exist
\[
  \sigma=\frac{2m-1}{2m-2}>1
\]
and
\[
  A=A(m,\sqrt{K}D)\le C(m)e^{C(m)(1+\sqrt{K}D)}
\]
such that, for every $\psi\in C^\infty(M)$,
\begin{equation}\label{eq:sobolev}
  \|\psi\|_{2\sigma,f}^2
  \le
  A\bigl(D^2\|\nabla\psi\|_{2,f}^2+\|\psi\|_{2,f}^2\bigr).
\end{equation}
\end{lemma}
\begin{proof}
Fix $p\in M$. Since $D=\diam(M)$, we have $\mu(B_p(D))=\mu(M)$.  Let $\psi\in C^\infty(M)$ and set
\[
  \psi_M=\frac1{\mu(M)}\int_M\psi\dmu.
\]
For $y\in B_p(D)$, a set of full weighted measure, choose a minimizing geodesic
\[
  \gamma:[0,L]\to M,
  \qquad
  \gamma(0)=p,
  \qquad
  \gamma(L)=y,
  \qquad
  L=d(p,y)<D.
\]
Set
\[
  x_i=\gamma(L(1-2^{-i})),
  \qquad
  \rho_i=D2^{-i},
  \qquad
  B_i=B_{x_i}(\rho_i),
  \qquad i=0,1,2,\ldots.
\]
Then $x_0=p$, $\mu(B_0)=\mu(M)$, $\psi_{B_0}=\psi_M$, $x_i\to y$, $\rho_i\to0$, and
\[
  d(x_i,y)=L2^{-i}<D2^{-i}=\rho_i.
\]
Thus $y\in B_i$ and, since $\psi$ is continuous,
\begin{equation}\label{eq:averageconv}
  \psi_{B_i}\to \psi(y).
\end{equation}
Furthermore,
\[
  d(x_i,x_{i+1})=L2^{-(i+1)}\le D2^{-(i+1)}=\rho_{i+1}.
\]
Define
\[
  E_i=B_{x_{i+1}}(\rho_{i+1}/2).
\]
Then $E_i\subset B_i\cap B_{i+1}$.  By the volume comparison and lower bound in
Lemma~\ref{lem:jacobian},
\begin{equation}\label{eq:volcompEi}
  \mu(B_i)\le C_D\mu(E_i),
  \qquad
  \mu(B_{i+1})\le C_D\mu(E_i).
\end{equation}
Using \eqref{eq:averageconv},
\[
  |\psi_M-\psi(y)|
  \le
  \sum_{i=0}^\infty |\psi_{B_i}-\psi_{B_{i+1}}|
  \le
  \sum_{i=0}^\infty
  \bigl(|\psi_{B_i}-\psi_{E_i}|+|\psi_{E_i}-\psi_{B_{i+1}}|\bigr).
\]
By \eqref{eq:volcompEi}, Cauchy--Schwarz, and Lemma~\ref{lem:poincare},
\[
  |\psi_{B_i}-\psi_{E_i}|
  \le
  C_D\rho_i
  \left(
    \frac1{\mu(B_i)}\int_{B_i}|\nabla\psi|^2\dmu
  \right)^{1/2}.
\]
The same estimate holds for $|\psi_{E_i}-\psi_{B_{i+1}}|$, after reindexing.  Therefore
\begin{equation}\label{eq:chainestimate}
  |\psi_M-\psi(y)|
  \le
  C_D\sum_{i=0}^\infty
  \rho_i
  \left(
    \frac1{\mu(B_i)}\int_{B_i}|\nabla\psi|^2\dmu
  \right)^{1/2}.
\end{equation}

Write $H=|\psi_M-\psi(y)|$, $G_i=\mu(B_i)^{-1}\int_{B_i}|\nabla\psi|^2\dmu$, and let $L_0$ be the constant in \eqref{eq:chainestimate}. Since $S=\sum_i\sqrt{\rho_i}=\sqrt D/(1-2^{-1/2})$, some $i$ satisfies $\sqrt{\rho_i G_i}\ge H/(L_0S)$. Otherwise multiplication by $\sqrt{\rho_i}$ and summation would give $L_0\sum_i\rho_i\sqrt{G_i}<H$, contrary to \eqref{eq:chainestimate}. Squaring and absorbing the numerical factor gives
\begin{equation}\label{eq:pointwise1}
  |\psi_M-\psi(y)|^2
  \le
  C_DD\rho_i
  \frac1{\mu(B_i)}\int_{B_i}|\nabla\psi|^2\dmu.
\end{equation}
Using \eqref{eq:lowerball},
\[
  \rho_i\le C_DD\left(\frac{\mu(B_i)}{\mu(M)}\right)^{1/m}.
\]
Substituting into \eqref{eq:pointwise1}, we get
\begin{equation}\label{eq:pointwise2}
  |\psi_M-\psi(y)|^2
  \le
  C_DD^2\mu(M)^{-1/m}\mu(B_i)^{1/m-1}
  \int_{B_i}|\nabla\psi|^2\dmu.
\end{equation}

For $t>0$, set
\[
  E_t=\{y\in B_p(D):|\psi(y)-\psi_M|\ge t\}.
\]
This set has the same measure as the corresponding superlevel set in $M$. For each $y\in E_t$, choose the ball $B_y=B_i(y)$ furnished by \eqref{eq:pointwise2}.
The family $\{B_y:y\in E_t\}$ covers $E_t$.  By the Vitali $5r$-covering lemma,
there is a countable disjoint subfamily $\{B_{y_k}\}_k$ such that
\[
  E_t\subset \bigcup_k 5B_{y_k}.
\]
Write $B_k=B_{y_k}$.  For a selected ball of radius $r_k$, set $R_k=\min(5r_k,D)$. The enlarged ball has the same measure as the concentric ball of radius $R_k$; if $5r_k\ge D$ that measure is $\mu(M)$. Since $R_k/r_k\le5$, \eqref{eq:vcomp} gives $\mu(5B_k)\le 5^m C_J\mu(B_k)$. Consequently,
\begin{equation}\label{eq:vitali}
  \mu(E_t)\le \sum_k\mu(5B_k)\le C_D\sum_k\mu(B_k).
\end{equation}
Since $0<1-1/m<1$, \eqref{eq:vitali} implies
\begin{equation}\label{eq:vitali2}
  \mu(E_t)^{1-1/m}\le C_D\sum_k \mu(B_k)^{1-1/m}.
\end{equation}
For each selected ball $B_k=B_{y_k}$, the generating point $y_k$ belongs to $E_t$.
Thus $t^2\le |\psi(y_k)-\psi_M|^2$, and \eqref{eq:pointwise2} gives
\[
  \mu(B_k)^{1-1/m}
  \le
  \frac{C_DD^2}{t^2}\mu(M)^{-1/m}
  \int_{B_k}|\nabla\psi|^2\dmu.
\]
Summing over $k$ and using that the $B_k$ are disjoint gives
\begin{equation}\label{eq:weak1}
  \mu(E_t)^{1-1/m}
  \le
  \frac{C_DD^2}{t^2}\mu(M)^{-1/m}
  \int_M|\nabla\psi|^2\dmu.
\end{equation}
Equivalently, with
\[
  p_*:=\frac{2m}{m-1},
\]
\begin{equation}\label{eq:weak2}
  \mu(E_t)
  \le
  C_Dt^{-p_*}
  \left(D^2\mu(M)^{-1/m}\int_M|\nabla\psi|^2\dmu\right)^{m/(m-1)}.
\end{equation}
Now fix $q$ with $2<q<p_*$.  The layer-cake formula and \eqref{eq:weak2} give, for any
$T>0$,
\[
  \int_M |\psi-\psi_M|^q\dmu
  \le
  \mu(M)T^q+C(q,m)BT^{q-p_*},
\]
where
\[
  B=C_D\left(D^2\mu(M)^{-1/m}\int_M|\nabla\psi|^2\dmu\right)^{m/(m-1)}.
\]
If $\int_M|\nabla\psi|^2\dmu=0$, connectedness implies that $\psi$ is constant, and \eqref{eq:sobolev} holds for $A\ge1$. Otherwise take
\[
  T=\left(D^2\frac1{\mu(M)}\int_M|\nabla\psi|^2\dmu\right)^{1/2}.
\]
Then $B=C_D\mu(M)T^{p_*}$, hence
\[
  \int_M |\psi-\psi_M|^q\dmu
  \le C_DC(q,m)\mu(M)T^q.
\]
Fix
\[
  q=\frac{2m-1}{m-1}=2\sigma.
\]
Then $2<q<p_*$ and $C(q,m)$ depends only on $m$.  Therefore
\[
  \|\psi-\psi_M\|_{q,f}^2
  \le
  C_DD^2\|\nabla\psi\|_{2,f}^2.
\]
Finally, by the triangle inequality and Cauchy--Schwarz,
\[
  \|\psi\|_{q,f}
  \le
  \|\psi-\psi_M\|_{q,f}+|\psi_M|,
  \qquad
  |\psi_M|\le \|\psi\|_{2,f}.
\]
Squaring gives
\[
  \|\psi\|_{2\sigma,f}^2
  \le
  C_D\bigl(D^2\|\nabla\psi\|_{2,f}^2+\|\psi\|_{2,f}^2\bigr).
\]
Collecting the constants in the preceding estimates, we obtain
\[
\|\psi\|_{2\sigma,f}^{2}
\leq A\left(D^2\|\nabla\psi\|_{2,f}^{2}
+\|\psi\|_{2,f}^{2}\right).
\]
Here we choose $A\ge1$ depending only on $m$ and $D\sqrt K$, while the factor $D^2$ is explicit and is not absorbed into $A$. Under $g\mapsto c^2g$, one has $D\mapsto cD$ and $K\mapsto c^{-2}K$, so both $\sqrt K D$ and $D^2\|\nabla\psi\|_{2,f}^2$ are unchanged.
This proves Lemma~\ref{lem:sobolev}.
\end{proof}

\section{Proof of Theorem~\ref{thm:betti}}

Let
\[
  \mathcal H_f^1=\{\omega\in\Omega^1(M):d\omega=0,\ \delta_f\omega=0\}.
\]
Equivalently, $\mathcal H_f^1=\ker \Delta_{f,H}\cap\Omega^1(M)$. Lott's weighted de Rham isomorphism \cite[p.~870, Eq.~(2.13)]{Lott2003},
with his density $\phi=e^{-f}$ and $\widetilde\delta=\delta_f$, identifies each cohomology class with its unique weighted harmonic representative. In degree one this gives
\[
 \mathcal H_f^1\cong H^1_{\mathrm{dR}}(M;\mathbb R),\qquad
 \dim\mathcal H_f^1=b_1(M).
\]
It remains to estimate $\dim\mathcal H_f^1$.

Take $\omega\in\mathcal H_f^1$ and set $w=|\omega|$.  By Lemma~\ref{lem:bochner},
\[
  \frac12\Delta_f w^2=|\nabla\omega|^2+\Ric_f(\omega^\sharp,\omega^\sharp).
\]
Because
\[
  \Ric_f=\Ric_f^{m,n}+\frac1{m-n}df\otimes df
\]
and $m>n$, the curvature assumption implies
\[
  \Ric_f\ge -(m-1)K g.
\]
Therefore
\[
  \frac12\Delta_f w^2\ge |\nabla\omega|^2-(m-1)Kw^2.
\]
For $\varepsilon>0$, put $w_\varepsilon=(w^2+\varepsilon^2)^{1/2}$.
Since $|\nabla w_\varepsilon|=|\langle\nabla\omega,\omega\rangle|/w_\varepsilon
\le |\nabla\omega|$, we have
\[
  w_\varepsilon\Delta_f w_\varepsilon
  =\tfrac12\Delta_f w^2-|\nabla w_\varepsilon|^2
  \ge -\lambda w^2\ge -\lambda w_\varepsilon^2,
  \qquad \lambda=(m-1)K.
\]
Divide by $w_\varepsilon$, test against a nonnegative smooth function, and
let $\varepsilon\downarrow0$. Weighted self-adjointness and uniform convergence give
\begin{equation}\label{eq:wineq}
  \Delta_f w\ge -\lambda w \quad\text{in the weak sense}.
\end{equation}
For each $q\ge1$ use $w_\varepsilon^{2q-1}$ as a smooth test function in the regularized inequality. Integration by parts gives
\[
 (2q-1)\int_M w_\varepsilon^{2q-2}|\nabla w_\varepsilon|^2\dmu
 \le\lambda\int_M w_\varepsilon^{2q}\dmu.
\]
Applying \eqref{eq:sobolev} to $w_\varepsilon^q$ and using the chain rule yields
\[
 \|w_\varepsilon^q\|_{2\sigma,f}^2\le
 A\left(1+D^2\lambda\frac{q^2}{2q-1}\right)\|w_\varepsilon^q\|_{2,f}^2.
\]
For fixed $q$ the norms converge as $\varepsilon\downarrow0$ by uniform convergence.
Thus
\[
  \|w\|_{2q\sigma,f}
  \le
  \left[
    A\left(1+D^2\lambda\frac{q^2}{2q-1}\right)
  \right]^{1/(2q)}
  \|w\|_{2q,f}.
\]
Choose $q_j=\sigma^j$ and iterate.  Letting $N\to\infty$ gives
\[
  \|w\|_{\infty}\le C_*\|w\|_{2,f},
\]
where
\[
  C_*=
  \prod_{j=0}^{\infty}
  \left[
    A\left(1+D^2\lambda\frac{\sigma^{2j}}{2\sigma^j-1}\right)
  \right]^{\frac1{2\sigma^j}}.
\]
The product is finite because the logarithmic factor grows at most linearly in $j$, while
$\sum_{j\ge0}j\sigma^{-j}<\infty$.

Since $\sigma>1$, we have $\sigma^j\geq 1$ for all $j\geq 0$.
Set $x=D^2\lambda\geq 0$. Then
\[
\frac{\sigma^{2j}}{2\sigma^j-1}\leq \sigma^j,
\]
and hence
\[
\begin{aligned}
	0
	&\leq
	\log\left(1+x\frac{\sigma^{2j}}{2\sigma^j-1}\right)\\
	&\leq \log(1+x\sigma^j)\\
	&\leq \log(1+x)+j\log\sigma.
\end{aligned}
\]
The last inequality follows from
$1+x\sigma^j\leq (1+x)\sigma^j$.
Consequently, the series defining $\log C_*$ converges absolutely,
and
\[
\begin{aligned}
	\log C_*
	&=\frac{\log A}{2}
	\sum_{j=0}^{\infty}\frac{1}{\sigma^j}\\
	&\quad+\frac12\sum_{j=0}^{\infty}
	\frac{1}{\sigma^j}
	\log\left(
	1+D^2\lambda
	\frac{\sigma^{2j}}{2\sigma^j-1}
	\right)\\
	&\leq
	\frac{\sigma}{2(\sigma-1)}
	\log\bigl(A(1+D^2\lambda)\bigr)
	+\frac{\sigma\log\sigma}{2(\sigma-1)^2}.
\end{aligned}
\]
Using
\[
\sigma=\frac{2m-1}{2m-2},
\qquad
\lambda=(m-1)K,
\]
we obtain
\[
\frac{\sigma}{\sigma-1}=2m-1,
\qquad
\frac{\sigma}{(\sigma-1)^2}
=2(m-1)(2m-1).
\]
Therefore,
\[
\begin{aligned}
	C_*
	&\leq
	\bigl[A(1+(m-1)KD^2)\bigr]^{\frac{2m-1}{2}}
	\sigma^{(m-1)(2m-1)}\\
	&=
	\bigl[A(1+(m-1)(\sqrt{K}D)^2)\bigr]^{\frac{2m-1}{2}}
	\sigma^{(m-1)(2m-1)}.
\end{aligned}
\]
Since
\[
A\leq C(m)e^{C(m)(1+\sqrt{K}D)},
\]
we conclude that $C_*$ depends only on $m$ and $\sqrt{K}D$.

Therefore every $\omega\in\mathcal H_f^1$ satisfies
\[
  \|\omega\|_\infty\le C_*\|\omega\|_{2,f}.
\]
Applying Lemma~\ref{lem:li} to
\[
  V=\mathcal H_f^1\subset \Gamma(T^*M),
\]
and using $\rank(T^*M)=n$, we get
\[
  \dim\mathcal H_f^1\le nC_*^2.
\]
Since $\dim\mathcal H_f^1=b_1(M)$, this proves Theorem~\ref{thm:betti}.

\begin{remark}[The nonnegative curvature case]
The infinite-product estimate is not asserted to be optimal. When $K=0$, the integrated weighted Bochner identity gives
\[
 0=\int_M\bigl(|\nabla\omega|^2+
       \Ric_f(\omega^\sharp,\omega^\sharp)\bigr)\dmu
 \qquad(\omega\in\mathcal H_f^1).
\]
Both terms are nonnegative, so every weighted harmonic one-form is parallel. On a connected manifold, evaluation at any point is injective on parallel one-forms. Hence $b_1(M)\le n$, recovering the classical nonnegative-curvature conclusion; see also \cite[Theorem~1(3)]{Lott2003}.
\end{remark}

\section*{Statements and Declarations}

Supported by the National Natural Science Foundation of China (grant no. 11971355) and Natural Science Foundation of Zhejiang Province (grant no. LY22A010007). The authors have no relevant financial or non-financial interests to disclose.
Data sharing not applicable to this article as no datasets were generated or analysed during the current study.

\end{document}